\documentclass[11pt,a4paper]{amsart}

\usepackage[T1]{fontenc}
\usepackage[utf8]{inputenc}
\usepackage{lmodern}
\usepackage[british]{babel}
\usepackage{amsmath,amssymb}
\usepackage[margin=2.7cm]{geometry}
\usepackage{booktabs}
\usepackage{microtype}
\usepackage[colorlinks=true,linkcolor=blue,citecolor=blue,urlcolor=blue]{hyperref}

\theoremstyle{plain}
\newtheorem{theorem}{Theorem}[section]
\newtheorem{lemma}[theorem]{Lemma}
\newtheorem{proposition}[theorem]{Proposition}
\newtheorem{corollary}[theorem]{Corollary}
\newtheorem{conjecture}[theorem]{Conjecture}
\theoremstyle{definition}
\newtheorem{remark}[theorem]{Remark}
\newtheorem{example}[theorem]{Example}
\newtheorem{question}[theorem]{Question}

\newcommand{\N}{\mathbb{N}}
\newcommand{\Z}{\mathbb{Z}}
\newcommand{\R}{\mathbb{R}}
\newcommand{\intr}{\operatorname{int}}

\title[Sum of two central Cantor sets]{Sum of two central Cantor sets which
is a Cantorval with no interval in the middle}

\author{Jacek Marchwicki}
\address{Faculty of Mathematics and Computer Science\\
University of Warmia and Mazury in Olsztyn\\
S\l oneczna 54, 10-710 Olsztyn\\
Poland\\
ORCID: 0000-0003-3712-8289}
\email{jacek.marchwicki@uwm.edu.pl}


\begin{document}

\begin{abstract}
Let $C\subset[0,1]$ be the central Cantor set obtained by removing
alternately the middle $\tfrac19$ and the middle $\tfrac12$ of every
interval, that is, the achievement set $C=E(5,3;\tfrac19)$ of a fast
convergent multigeometric series. We show that $C+C$ is a Cantorval whose
centre $1$ is not an interior point: the intervals
$\bigl(1+\tfrac{11}{9^{j+2}},\,1+\tfrac{12}{9^{j+2}}\bigr)$, $j\ge 0$, are
gaps of $C+C$. Equivalently, $C-C$ has non-empty interior but $0$ is not an
interior point of $C-C$. This gives a negative answer to Conjecture~4.2 of
Nowakowski~\cite{No} and to Problem~14 in the survey of G\l\k{a}b and
Prus-Wi\'sniowski~\cite{GP}. The non-empty interior comes from Kenyon's
theorem on digit sets forming a complete residue system. We then give a
general criterion which produces infinitely many pairwise non-proportional
examples, among them $E(7,3;\tfrac19)$, $E(8,3;\tfrac19)$ and
$E(10,5,3;\tfrac1{19})$, and we show that none of its three conditions can
be omitted. Finally we discuss sums of three and more copies. For
$C=E(13,7,4;\tfrac1{25})$ the set $C+C$ is a Cantorval with no interval in
the middle, while $C+C+C$ is a Cantorval which does have one; for
$C=E(6,1;\tfrac19)$ it is the other way round. We also construct a central
Cantor set $C$ such that $C+C+C$ has an interval in the middle but
$C+C+C+C$ does not.
\end{abstract}

\maketitle

\section{The problem}

\subsection*{Achievement sets}

For a sequence $(x_n)$ of positive numbers with $\sum x_n<\infty$, the set
\[
  E(x_n)=\Bigl\{\sum_{n\in A}x_n : A\subset\N\Bigr\}
\]
of all subsums of the series is called its \emph{achievement set}. We write
$r_n=\sum_{i>n}x_i$ for the remainders of the series. The study of such
sets goes back to Kakeya~\cite{Ka}: if the series is \emph{fast convergent},
that is, $x_n>r_n$ for every~$n$, then $E(x_n)$ is a Cantor set; and if
$(x_n)$ is non-increasing, then $E(x_n)$ is a finite union of closed
intervals if and only if $x_n\le r_n$ for all but finitely many~$n$ (and an
interval if and only if $x_n\le r_n$ for all~$n$).
Guthrie and Nymann~\cite{GN} (see also~\cite{NS}) proved that $E(x_n)$ is
always of one of three types: a finite union of closed intervals, a Cantor
set, or a \emph{Cantorval}, i.e.\ a set homeomorphic to the
Guthrie--Nymann set $E\bigl(\tfrac34,\tfrac24,\tfrac3{16},\tfrac2{16},\dots\bigr)$.
All we need from this trichotomy is the following consequence: \emph{an
achievement set is a Cantorval if and only if it has non-empty interior and
is not a finite union of intervals.}

\subsection*{Multigeometric series and Kenyon's theorem}

For positive integers $k_1,\dots,k_m$ and $q\in(0,1)$ we use the usual
notation for multigeometric series \cite{BFS},
\[
  E(k_1,\dots,k_m;q)=E\bigl(k_1q,\dots,k_mq,\;k_1q^2,\dots,k_mq^2,\;\dots\bigr).
\]
Grouping the terms into blocks of length $m$ we see that
\[
  E(k_1,\dots,k_m;q)=E(\Sigma;q):=\Bigl\{\sum_{j=1}^{\infty}\sigma_jq^j:\ \sigma_j\in\Sigma\Bigr\},
\]
where $\Sigma$ is the set of all subsums of $k_1+\dots+k_m$. The same is
true for sums of several copies of such a set, with a larger digit
set~$\Sigma$. Hence the topological type of the achievement set of a
multigeometric series is governed by the self-similar set $E(\Sigma;q)$;
see~\cite{BBFS}.

The hard part in recognising a Cantorval is usually to show that the set
has non-empty interior. For ratios $q=\tfrac1N$ there is an arithmetic tool
for this, which goes back to the paper of Kenyon~\cite{Ke} on projections
of the one-dimensional Sierpi\'nski gasket. Kenyon considered the sets
$E\bigl(\{0,u,v\};\tfrac13\bigr)$ for coprime integers $u,v$ and proved
that such a set has positive Lebesgue measure if and only if
$u+v\equiv0\pmod3$, that is, if and only if the three digits form a
complete residue system modulo~$3$; in that case the set contains an
interval, has measure~$1$, and its integer translates tile the line
\cite[Theorem~2, Lemmas~3 and~5]{Ke}. This result, now known as
\emph{Kenyon's theorem}, was recently revisited by G\l\k{a}b and
Kula~\cite{GK}: for arbitrary finite digit sets $\Sigma\subset\R$ with
$q\,|\Sigma|=1$ they give several equivalent conditions for $E(\Sigma;q)$
to contain an interval, and a complete characterisation when $|\Sigma|$ is
prime. As they point out, determining the type of the achievement set of a
multigeometric series reduces to deciding whether the corresponding set
$E(\Sigma;q)$ contains an interval. In practice this makes Kenyon's theorem
an important and comparatively easy tool for recognising Cantorvals among
multigeometric series with ratio~$\tfrac1N$: \emph{it suffices to check that
the digit set contains a complete residue system modulo~$N$}. This is the
only way in which non-empty interior is established in this paper; the
implication we use is proved in Lemma~\ref{lem:kenyon}.

\subsection*{Central Cantor sets}

Let $a=(a_n)\in(0,1)^{\N}$. The \emph{central Cantor set} $C_a\subset[0,1]$
is constructed as follows: from $[0,1]$ we remove the concentric open
interval of length $a_1$, and in the $n$-th step, from each of the $2^{n-1}$
remaining intervals, of length $d_{n-1}$, we remove the concentric open
interval of length $a_nd_{n-1}$; thus $d_n=\tfrac12(1-a_n)d_{n-1}$. It is
well known that central Cantor sets are precisely the achievement sets of
fast convergent series with sum~$1$: if $x_n>r_n$ for all~$n$ and
$\sum x_n=1$, then $E(x_n)=C_a$ with $d_n=r_n$ and
$a_n=(x_n-r_n)/r_{n-1}$ (where $r_0=1$); see Lemma~\ref{lem:central} for
the argument in the case of interest.

A central Cantor set $C$ is symmetric, $C=1-C$, hence
\[
  C-C=(C+C)-1 .
\]
Moreover, if $C=E(x_n)$, then $C+C=E(y_n)$ for the \emph{doubled} sequence
$(y_n)=(x_1,x_1,x_2,x_2,\dots)$. So the trichotomy applies to $C+C$ and to
$C-C$ (cf.~\cite{AI}). For the middle-$\alpha$ Cantor set ($a_n=\alpha$ for
all~$n$) Kraft~\cite{Kr} showed that $C-C=[-1,1]$ if $\alpha\le\tfrac13$
and that $C-C$ is a Cantor set if $\alpha>\tfrac13$. In general, $C_a-C_a$
is a finite union of intervals if and only if $a_n\le\tfrac13$ for all but
finitely many~$n$, and for suitable sequences~$a$ it is a Cantorval; see
\cite{FN,No}.

\subsection*{The conjecture}

Deciding when $C_a-C_a$ is a Cantor set and when it is a Cantorval is
difficult. In this context Nowakowski stated the following conjecture.

\begin{conjecture}[{\cite[Conjecture~4.2]{No}}]\label{conj}
For every $a\in(0,1)^{\N}$, if\/ $\intr(C_a-C_a)\neq\emptyset$, then
$0\in\intr(C_a-C_a)$.
\end{conjecture}

The same question appears as Problem~14 in the recent survey~\cite{GP} by
G\l\k{a}b and Prus-Wi\'sniowski. The interest in it is explained there: a
positive answer would reduce the question whether $C_a-C_a$ is a Cantor
set to the behaviour of the gaps of $C_a-C_a$ near~$0$.

If $C_a-C_a$ is a finite union of intervals, then $0$ is one of its interior
points (indeed, then $a_n\le\tfrac13$ for all $n>N$, and the difference set
of the $N$-th tail of the series is the whole interval $[-d_N,d_N]$). Hence
the conjecture concerns Cantorvals only, and in terms of
sums it reads: \emph{if $C+C$ is a Cantorval, must it contain an interval
around its centre $1$?} We show that the answer is negative.

\begin{theorem}\label{thm:main}
Let
\[
  x_{2k-1}=\frac{5}{9^k},\qquad x_{2k}=\frac{3}{9^k}\qquad(k\ge 1),
\]
and let $C=E(x_n)=E(5,3;\tfrac19)$. Then:
\begin{enumerate}
\item[\textup{(a)}] $C$ is the central Cantor set $C_a$ with
  $a=\bigl(\tfrac19,\tfrac12,\tfrac19,\tfrac12,\dots\bigr)$;
\item[\textup{(b)}] $C+C$ is a Cantorval, and
  $\bigl[\tfrac{11}{9},\tfrac43\bigr]\subset C+C$;
\item[\textup{(c)}] for every $j\ge 0$ the interval
  \[
    G_j=\Bigl(1+\frac{11}{9^{j+2}},\;1+\frac{12}{9^{j+2}}\Bigr)
  \]
  is a gap of $C+C$, i.e.\ a bounded component of\/ $\R\setminus(C+C)$.
\end{enumerate}
Consequently $1\in(C+C)\setminus\intr(C+C)$; equivalently,
$\intr(C-C)\ne\emptyset$ but $0\notin\intr(C-C)$. Thus
Conjecture~\textup{\ref{conj}} fails for
$a=\bigl(\tfrac19,\tfrac12,\tfrac19,\tfrac12,\dots\bigr)$.
\end{theorem}

Theorem~\ref{thm:main} is proved in Section~\ref{sec:counter}; parts (a),
(b) and (c) are obtained in Subsections~\ref{sec:C}, \ref{sec:double}
and~\ref{sec:gaps}, respectively. The example is not isolated. In
Section~\ref{sec:general} we prove a general criterion
(Theorems~\ref{thm:general} and~\ref{thm:criterion}), use it to exhibit
infinitely many pairwise non-proportional multigeometric examples, and
show that none of its three conditions can be dropped. In
Section~\ref{sec:more} we look at sums of three and more copies of~$C$.

\section{Counterexample to a conjecture of Nowakowski}
\label{sec:counter}

In this section we prove Theorem~\ref{thm:main}.

\subsection{The Cantor set \texorpdfstring{$C=E(5,3;\frac19)$}{C = E(5,3;1/9)}}
\label{sec:C}

The sequence $(x_n)=\bigl(\tfrac59,\tfrac39,\tfrac5{81},\tfrac3{81},\dots\bigr)$
is decreasing, $x_{n+2}=\tfrac19x_n$, and
$\sum x_n=\tfrac89\bigl(1+\tfrac19+\tfrac1{81}+\dots\bigr)=1$. Its
remainders $r_n=\sum_{i>n}x_i$ satisfy $r_{n+2}=\tfrac19r_n$, and
$r_0=1$, $r_1=\tfrac49$, $r_2=\tfrac19$; hence
\[
  r_{2k-1}=\frac{4}{9^k},\qquad r_{2k}=\frac{1}{9^k}\qquad(k\ge1).
\]

\begin{lemma}\label{lem:central}
We have $x_n>r_n$ for every $n$, and $C=E(x_n)$ is the central Cantor set
$C_a$ with $a=\bigl(\tfrac19,\tfrac12,\tfrac19,\tfrac12,\dots\bigr)$.
\end{lemma}

\begin{proof}
For the first two indices, $x_1=\tfrac59>\tfrac49=r_1$ and
$x_2=\tfrac39>\tfrac19=r_2$. Since $x_{n+2}=\tfrac19x_n$ and
$r_{n+2}=\tfrac19r_n$, the inequality $x_n>r_n$ follows for all~$n$ by
self-similarity.

Let $E_n=E\bigl((x_i)_{i>n}\bigr)$, so that $E_0=C$, $\min E_n=0$ and
$\max E_n=r_n$. Deciding whether $x_n$ is used or not gives
\[
  E_{n-1}=E_n\cup(x_n+E_n),\qquad E_n\subset[0,r_n],\qquad
  x_n+E_n\subset[x_n,r_{n-1}] .
\]
As $x_n>r_n$, the two pieces are separated by the open interval $(r_n,x_n)$,
which is concentric with $[0,r_{n-1}]$ because $r_n+x_n=r_{n-1}$. Hence, by
induction, $C$ arises from $[0,1]$ by removing in the $n$-th step, from each
of the $2^{n-1}$ intervals of length $r_{n-1}$, the concentric open interval
of length $x_n-r_n$. Therefore $C=C_a$ with $a_n=(x_n-r_n)/r_{n-1}$, that is,
\[
  a_{2k-1}=\frac{1/9^{k}}{1/9^{k-1}}=\frac19,\qquad
  a_{2k}=\frac{2/9^{k}}{4/9^{k}}=\frac12 .\qedhere
\]
\end{proof}

This proves part~(a) of Theorem~\ref{thm:main}. Note that $a_{2k}>\tfrac13$,
so $C-C$ is not a finite union of intervals; we verify this directly below.

\subsection{The doubled sequence and the Cantorval \texorpdfstring{$C+C$}{C+C}}
\label{sec:double}

Let $(y_n)$ be the doubled sequence,
\[
  y_{2n-1}=y_{2n}=x_n\qquad(n\ge1),
\]
so that $C+C=E(y_n)\subset[0,2]$. We denote the tails of this series by
$t_n=\sum_{i>n}y_i$. Clearly
\[
  t_{2n}=2r_n,\qquad t_{2n-1}=x_n+2r_n .
\]
The sequence $(y_n)$ is non-increasing, $y_{n+4}=\tfrac19y_n$ and
$t_{n+4}=\tfrac19t_n$. Explicitly, for $k\ge1$:
\begin{center}
\begin{tabular}{lcccc}
\toprule
$n$ & $4k-3$ & $4k-2$ & $4k-1$ & $4k$\\
\midrule
$9^k\,y_n$ & $5$ & $5$ & $3$ & $3$\\
$9^k\,t_n$ & $13$ & $8$ & $5$ & $2$\\
\bottomrule
\end{tabular}
\end{center}
Thus $y_n\le t_n$ unless $n$ is divisible by~$4$, whereas
\begin{equation}\label{eq:strict}
  y_{4k}=\frac{3}{9^k}>\frac{2}{9^k}=t_{4k}\qquad(k\ge1).
\end{equation}
The set $E(y_n)$ is self-similar: since $y_{n+4}=\tfrac19y_n$,
\begin{equation}\label{eq:selfsim}
  E\bigl((y_n)_{n>4k}\bigr)=\frac{1}{9^k}\,E(y_n)\subset\Bigl[0,\frac{2}{9^k}\Bigr]
  \qquad(k\ge0).
\end{equation}

\begin{lemma}\label{lem:gaps0}
For every $k\ge1$ the interval $(t_{4k},y_{4k})=\bigl(\tfrac{2}{9^k},\tfrac{3}{9^k}\bigr)$
is a gap of $E(y_n)$. In particular, $C+C$ is not a finite union of
intervals.
\end{lemma}

\begin{proof}
Let $s=\sum_{n\in A}y_n$. If $A$ contains some $n\le 4k$, then
$s\ge y_n\ge y_{4k}$, because $(y_n)$ is non-increasing: $s$ is too large.
If $A$ contains no $n\le4k$, then $s\le t_{4k}$: $s$ is too small. By
\eqref{eq:strict} nothing falls into $(t_{4k},y_{4k})$, while both end
points $t_{4k}$ and $y_{4k}$ belong to $E(y_n)$. So $E(y_n)$ has infinitely
many gaps.
\end{proof}

It remains to show that $C+C$ has non-empty interior, and this is where
Kenyon's theorem enters. Grouping the terms
$y_{4k-3},\dots,y_{4k}$, whose subsums are the numbers
$(5\delta+3\delta')/9^k$ with $\delta,\delta'\in\{0,1,2\}$, we obtain
\[
  C+C=E(y_n)=E\bigl(\Sigma;\tfrac19\bigr),
  \qquad
  \Sigma=\{0,3,5,6,8,10,11,13,16\}.
\]
The nine elements of $\Sigma$ are congruent to $0,3,5,6,8,1,2,4,7$ modulo
$9$: \emph{$\Sigma$ is a complete residue system modulo~$9$}. So we are
exactly in the situation of Kenyon's theorem, with nine digits and base~$9$
in place of three digits and base~$3$ (here $q\,|\Sigma|=1$, as
in~\cite{GK}). We only need the easy part of the theorem, namely that the
integer translates of the set cover the line. We state it in the generality
needed later; the argument is the counting of residues from~\cite{Ke}.

\begin{lemma}[Kenyon's criterion]\label{lem:kenyon}
Let $N\ge2$ be an integer and let $\Sigma\subset\Z$ be a finite set with
$0\in\Sigma$ which contains a complete residue system modulo~$N$. Then
$K=E\bigl(\Sigma;\tfrac1N\bigr)$ satisfies $K+\Z=\R$. In particular, $K$
has non-empty interior.
\end{lemma}

\begin{proof}
First, for every $m\ge1$ the set
$\Sigma^{(m)}=\bigl\{\sum_{j=1}^{m}N^{m-j}\sigma_j:\sigma_j\in\Sigma\bigr\}$
contains all residues modulo $N^m$. This is clear for $m=1$. For $m>1$
and an integer $\rho$, choose $\sigma_m\in\Sigma$ with
$\sigma_m\equiv\rho\pmod N$, and then, by the induction hypothesis,
$\sigma_1,\dots,\sigma_{m-1}\in\Sigma$ with
$\sum_{j=1}^{m-1}N^{m-1-j}\sigma_j\equiv(\rho-\sigma_m)/N\pmod{N^{m-1}}$;
multiplying by $N$ and adding $\sigma_m$ gives
$\sum_{j=1}^{m}N^{m-j}\sigma_j\equiv\rho\pmod{N^m}$.

Now let $p\in\Z$ and $m\ge1$. Choosing $\sigma_1,\dots,\sigma_m\in\Sigma$
with $\sum_{j=1}^{m}N^{m-j}\sigma_j\equiv p\pmod{N^m}$ and dividing by
$N^m$ we get
\[
  \frac{p}{N^m}-\sum_{j=1}^{m}\frac{\sigma_j}{N^j}\in\Z ,
\]
and $\sum_{j=1}^{m}\sigma_j/N^j\in K$ because $0\in\Sigma$. Hence the
dense set $\{p/N^m:p\in\Z,\ m\ge1\}$ is contained in $K+\Z$. The
latter set is closed, since $K$ is compact, so it equals~$\R$. Finally,
$[0,1]$ is covered by finitely many of the closed sets $K+z$, $z\in\Z$, so
one of them, and hence $K$, has non-empty interior by the Baire category
theorem.
\end{proof}

\begin{corollary}\label{cor:interval}
$\bigl[\tfrac{11}{9},\tfrac43\bigr]\subset C+C$. Consequently $C+C$ is a
Cantorval.
\end{corollary}

\begin{proof}
Let $u\in\bigl(\tfrac29,\tfrac39\bigr)$. By Lemma~\ref{lem:kenyon},
$u=e+z$ with $e\in E(y_n)\subset[0,2]$ and $z\in\Z$; hence
$z\in\{-1,0\}$. By Lemma~\ref{lem:gaps0} (with $k=1$) we have
$u\notin E(y_n)$, so $z=-1$ and $u+1\in E(y_n)$. Thus
$\bigl(\tfrac{11}{9},\tfrac{12}{9}\bigr)\subset E(y_n)$, and the closed
interval is contained in $E(y_n)$ as well, because $E(y_n)$ is closed.
So $C+C$ has non-empty interior, and by Lemma~\ref{lem:gaps0} it is not a
finite union of intervals. By the Guthrie--Nymann trichotomy it is a
Cantorval.
\end{proof}

This proves part~(b) of Theorem~\ref{thm:main}. By the symmetry
$s\mapsto2-s$ of $C+C$ we also have
$\bigl[\tfrac23,\tfrac79\bigr]\subset C+C$.

\subsection{Gaps accumulating at the centre}
\label{sec:gaps}

We now prove part~(c) of Theorem~\ref{thm:main}, which is the heart of the
matter. Recall that
$G_j=\bigl(1+\tfrac{11}{9^{j+2}},\,1+\tfrac{12}{9^{j+2}}\bigr)$.

Every $s\in E(y_n)$ can be written as
\begin{equation}\label{eq:decomp}
  s=h+T,\qquad h=\frac{5\delta_1+3\delta_2}{9},\qquad
  T\in E\bigl((y_n)_{n>4}\bigr)=\tfrac19E(y_n)\subset\bigl[0,\tfrac29\bigr],
\end{equation}
where $\delta_1\in\{0,1,2\}$ is the number of the terms $y_1=y_2=\tfrac59$
used in~$s$, $\delta_2\in\{0,1,2\}$ is the number of the terms
$y_3=y_4=\tfrac39$ used in~$s$, and $T$ is the part of the sum coming from
the terms $y_n$ with $n>4$; see~\eqref{eq:selfsim}. The possible values of
$h$ are
\[
  0,\ \tfrac39,\ \tfrac59,\ \tfrac69,\ \tfrac89,\ \tfrac{10}9,\ \tfrac{11}9,\
  \tfrac{13}9,\ \tfrac{16}9 .
\]

\begin{theorem}\label{thm:gaps}
For every $j\ge0$ we have $G_j\cap(C+C)=\emptyset$, and both end points of
$G_j$ belong to $C+C$.
\end{theorem}

\begin{proof}
We prove $G_j\cap E(y_n)=\emptyset$ by induction on~$j$.

\smallskip\noindent
\emph{The case $j=0$.} Here
$G_0=\bigl(\tfrac{92}{81},\tfrac{93}{81}\bigr)$. Let $s=h+T$ be as
in~\eqref{eq:decomp}.
\begin{itemize}
\item If $h\ge\tfrac{11}{9}$, then $s\ge\tfrac{99}{81}>\tfrac{93}{81}$:
  too large.
\item If $h\le\tfrac89$, then
  $s\le\tfrac89+\tfrac29=\tfrac{90}{81}<\tfrac{92}{81}$: too small.
\item If $h=\tfrac{10}{9}=\tfrac{90}{81}$ (both terms $\tfrac59$ are used
  and no term $\tfrac39$), then $s\in G_0$ would mean
  $T\in\bigl(\tfrac{2}{81},\tfrac{3}{81}\bigr)=(t_8,y_8)$. But $T$ is a sum
  of terms $y_n$ with $n>4$: if it uses one of $y_5,\dots,y_8$, then
  $T\ge y_8=\tfrac{3}{81}$, which is too large; if it uses none of them,
  then $T\le t_8=\tfrac{2}{81}$, which is too small.
\end{itemize}
Hence $G_0\cap E(y_n)=\emptyset$.

\smallskip\noindent
\emph{The induction step.} Let $j\ge1$ and assume
$G_{j-1}\cap E(y_n)=\emptyset$. Note that
$G_j\subset\bigl(1,\,1+\tfrac{12}{729}\bigr)\subset\bigl(1,\tfrac{10}{9}\bigr)$.
Let $s=h+T$ be as in~\eqref{eq:decomp}.
\begin{itemize}
\item If $h\ge\tfrac{10}{9}$, then $s\ge\tfrac{10}{9}$: too large.
\item If $h\le\tfrac69$, then $s\le\tfrac69+\tfrac29=\tfrac89<1$: too
  small.
\item If $h=\tfrac89$ (exactly one term $\tfrac59$ and exactly one term
  $\tfrac39$ are used), then $s\in G_j$ would give
  \[
    9T=9\Bigl(s-\frac89\Bigr)\in
    \Bigl(1+\frac{11}{9^{j+1}},\,1+\frac{12}{9^{j+1}}\Bigr)=G_{j-1}.
  \]
  But $9T\in E(y_n)$ by~\eqref{eq:decomp}, which contradicts the induction
  hypothesis.
\end{itemize}
Hence $G_j\cap E(y_n)=\emptyset$.

\smallskip\noindent
\emph{The end points.} Put
\[
  S_j=(y_1+y_3+\dots+y_{4j-1})+y_{4j+1}+y_{4j+2}
     =(x_1+\dots+x_{2j})+2x_{2j+1}
     =\Bigl(1-\frac1{9^j}\Bigr)+\frac{10}{9^{j+1}}
     =1+\frac{1}{9^{j+1}} .
\]
Since $t_{4j+8}=\tfrac{2}{9^{j+2}}$ and $y_{4j+8}=\tfrac{3}{9^{j+2}}$, the
end points of $G_j$ are
\[
  1+\frac{11}{9^{j+2}}=S_j+t_{4j+8},\qquad
  1+\frac{12}{9^{j+2}}=S_j+y_{4j+8},
\]
and both are subsums of $\sum y_n$.
\end{proof}

\begin{proof}[Proof of Theorem~\ref{thm:main}, conclusion]
By Theorem~\ref{thm:gaps} each $G_j$ is a gap of $C+C$, which is~(c). The
gaps $G_j$ converge to $1$, and $1=y_1+y_3+y_5+\dots\in C+C$, so $1$ is not
an interior point of $C+C$. Since $C-C=(C+C)-1$, the set $C-C$ contains the
interval $\bigl[\tfrac29,\tfrac13\bigr]$ by Corollary~\ref{cor:interval},
while the intervals $\bigl(\tfrac{11}{9^{j+2}},\tfrac{12}{9^{j+2}}\bigr)$
are disjoint from $C-C$; hence $0\in(C-C)\setminus\intr(C-C)$.
\end{proof}

\begin{remark}[What the proof says about subsums]
Unwinding the induction, a subsum of $\sum y_n$ lying strictly between the
end points of $G_j$ would have to use exactly one copy of each of
$x_1,\dots,x_{2j}$, both copies of $x_{2j+1}$ and no copy of $x_{2j+2}$,
which gives $S_j=1+9^{-(j+1)}$; the remaining terms would then have to
produce a number in $(t_{4j+8},y_{4j+8})$, which is impossible by the
strict inequality~\eqref{eq:strict}. By symmetry, the intervals $2-G_j$
are gaps of $C+C$ accumulating at $1$ from the left.
\end{remark}

\section{A general criterion and further examples}
\label{sec:general}

The example of Theorem~\ref{thm:main} is an instance of a general
phenomenon. For a central Cantor set $C=E(x_n)$ the number $x_k-r_k$ is the
length of the gap removed in the $k$-th step, and $r_n$ is the length of
the intervals of the $n$-th step. Put
\[
  m_n=\min_{k\le n}\,(x_k-r_k),
\]
the length of the shortest gap removed in the first $n$ steps.

\begin{theorem}\label{thm:general}
Let $C=E(x_n)$ be a central Cantor set such that $x_n>2r_n$ for infinitely
many~$n$ \textup{(}equivalently, $a_n>\tfrac13$ for infinitely many $n$,
i.e.\ $C-C$ is not a finite union of intervals\textup{)}. If
\[
  m_n\ge r_n\qquad\text{for infinitely many }n,
\]
then $0$ is not an interior point of $C-C$. Moreover, whenever $m_n>r_n$,
the interval $(r_n,m_n)$ is disjoint from $C-C$.
\end{theorem}

\begin{proof}
Write the elements of $D=C-C$ as $s=\sum\varepsilon_ix_i$ with
$\varepsilon_i\in\{-1,0,1\}$, and let
$D_n=\bigl\{\sum_{i>n}\varepsilon_ix_i\bigr\}\subset[-r_n,r_n]$ be the
difference set of the $n$-th tail.

\emph{Step 1.} If $s\in D$ and $\varepsilon_k\ne0$ for some $k\le n$, take
the first such~$k$; then $|s|\ge x_k-r_k\ge m_n$. Otherwise $s\in D_n$ and
$|s|\le r_n$. This proves the last assertion, and it shows that
$D\cap(-r_n,r_n)\subset D_n$ whenever $m_n\ge r_n$.

\emph{Step 2.} Let $i>n$ be such that $x_i>2r_i$. The set
$D_n+r_n=\bigl\{\sum_{l>n}\delta_lx_l:\delta_l\in\{0,1,2\}\bigr\}$ misses
the interval $(2r_i,x_i)$: a sum with $\delta_l\ne0$ for some $l\le i$ is
at least $x_l\ge x_i$, and any other sum is at most $2r_i$. Hence $D_n$
misses the non-empty open interval $J_n=(2r_i-r_n,\,x_i-r_n)$, and
$J_n\subset(-r_n,r_n)$ because $x_i\le r_{i-1}\le r_n$.

Consequently, for each of the infinitely many $n$ with $m_n\ge r_n$ the set
$D$ misses the non-empty open interval $J_n\subset(-r_n,r_n)$. Since
$r_n\to0$, the point $0$ is not an interior point of~$D$.
\end{proof}

In particular, if $C-C$ is a Cantorval and $0\in\intr(C-C)$, then
$m_n<r_n$ for all sufficiently large~$n$: some gap removed in the first
$n$ steps must be shorter than the intervals of the $n$-th step. The
assumption that $x_n>2r_n$ for infinitely many $n$ cannot be dropped here:
if $C-C$ is a finite union of intervals, then only $m_n\le r_n$ holds for
large~$n$, and equality may occur for every~$n$, as for the ternary Cantor
set, where $x_n=2r_n$, $m_n=r_n$ and $C-C=[-1,1]$. For
$C=E(5,3;\tfrac19)$ we have
$m_{2k}=9^{-k}=r_{2k}$, so Theorem~\ref{thm:general} applies (with
equality) and gives a second proof that $0\notin\intr(C-C)$: the gap of
the first step has exactly the length $\tfrac19$ of the intervals of the
second step, so that near $0$ the set $C-C$ is a scaled copy of itself,
and it is not an interval.

For multigeometric series the hypotheses of Theorem~\ref{thm:general} and
of Kenyon's criterion become three conditions on finitely many integers.

\begin{theorem}\label{thm:criterion}
Let $k_1>k_2>\dots>k_m\ge1$ and $N\ge2$ be integers, $w=k_1+\dots+k_m$
and $\tau=\frac{w}{N-1}$. Assume that
\begin{enumerate}
\item[\textup{(i)}] $k_i-(k_{i+1}+\dots+k_m)\ge2\tau$ for every
  $i=1,\dots,m$;
\item[\textup{(ii)}] $k_i>2(k_{i+1}+\dots+k_m)+2\tau$ for some $i$;
\item[\textup{(iii)}] the set
  $\Sigma=\bigl\{\sum_{i=1}^m\delta_ik_i:\delta_i\in\{0,1,2\}\bigr\}$
  contains a complete residue system modulo~$N$.
\end{enumerate}
Then $C=\frac1\tau E(k_1,\dots,k_m;\tfrac1N)$ is a central Cantor set in
$[0,1]$, the set $C+C$ is a Cantorval, and its centre $1$ is not an
interior point of $C+C$.
\end{theorem}

\begin{proof}
The multigeometric series $\sum_nx_n$ with
$(x_n)=(k_1,\dots,k_m;\tfrac1N)$, that is, with the terms
$x_{(j-1)m+i}=k_i/N^j$ for $j\ge1$ and $1\le i\le m$, has sum $\tau$, and
its remainders are
\[
  r_{(j-1)m+i}=\frac{k_{i+1}+\dots+k_m+\tau}{N^j},
  \qquad\text{in particular}\qquad r_{jm}=\frac{\tau}{N^j}.
\]
Let $n=(j-1)m+i$. By (i),
\[
  x_n-r_n=\frac{k_i-(k_{i+1}+\dots+k_m)-\tau}{N^j}\ \ge\ \frac{\tau}{N^j}=r_{jm}.
\]
Since the numbers $r_{jm}$ decrease with~$j$, we get $x_n-r_n\ge r_{jm}>0$
for all $n\le jm$. In particular the series is fast convergent, so $C$ is
a central Cantor set, and $m_{jm}\ge r_{jm}$ for every~$j$. Next, let $i$
be an index as in~(ii). Then for $n=(j-1)m+i$
\[
  x_n=\frac{k_i}{N^j}\ >\ \frac{2(k_{i+1}+\dots+k_m+\tau)}{N^j}=2r_n,
\]
so $x_n>2r_n$ for all $n\equiv i\pmod m$.
By Theorem~\ref{thm:general}, $0\notin\intr(C-C)$, and $C+C$ has
infinitely many gaps $(2r_n,x_n)$, exactly as in Lemma~\ref{lem:gaps0}.
Finally $\tau(C+C)=E\bigl(\Sigma;\tfrac1N\bigr)$, which has non-empty
interior by (iii) and Lemma~\ref{lem:kenyon}. By the trichotomy, $C+C$ is
a Cantorval.
\end{proof}

The three conditions play different roles. To see this we need a
companion of Lemma~\ref{lem:kenyon}, which produces an interval in the
middle as soon as the set is short enough.

\begin{proposition}\label{prop:middle}
Let $N\ge2$ and let $\Sigma\subset\Z$ be a finite set with $\min\Sigma=0$
which contains a complete residue system modulo~$N$. Let
$K=E\bigl(\Sigma;\tfrac1N\bigr)$ and $M=\max K=\frac{\max\Sigma}{N-1}$. If
$M<2$, then
\[
  [M-1,\,1]\subset K ,
\]
and this interval contains the midpoint $\tfrac M2$ of\/ $[0,M]$ in its
interior.
\end{proposition}

\begin{proof}
Let $u\in(M-1,1)$. By Lemma~\ref{lem:kenyon}, $u=e+z$ with
$e\in K\subset[0,M]$ and $z\in\Z$. Then $z=u-e$ satisfies $-1<z<1$, so
$z=0$ and $u\in K$. Since $K$ is closed, $[M-1,1]\subset K$; and
$M-1<\tfrac M2<1$ because $M<2$.
\end{proof}

\begin{corollary}\label{cor:middle}
Let $k_1>\dots>k_m\ge1$ and $N$ satisfy condition \textup{(iii)} of
Theorem~\textup{\ref{thm:criterion}}, and let
$C=\frac1\tau E(k_1,\dots,k_m;\tfrac1N)$. If $N>w+1$, that is, $\tau<1$,
then
\[
  \bigl[\,2-\tfrac1\tau,\ \tfrac1\tau\,\bigr]\subset C+C ,
\]
so $C+C$ contains an interval around its centre~$1$. Consequently,
conditions \textup{(i)--(iii)} together imply $N\le w+1$.
\end{corollary}

\begin{proof}
Apply Proposition~\ref{prop:middle} to $K=\tau(C+C)=E(\Sigma;\tfrac1N)$,
for which $M=2\tau<2$, and divide by~$\tau$. The last assertion follows
from Theorem~\ref{thm:criterion}.
\end{proof}

\begin{example}[The Guthrie--Nymann Cantorval]\label{ex:GN}
The Guthrie--Nymann set is
$E(3,2;\tfrac14)=E\bigl(\{0,2,3,5\};\tfrac14\bigr)$. Its digit set is a
complete residue system modulo~$4$ and $M=\tfrac53<2$, so
Proposition~\ref{prop:middle} gives the well-known fact that it contains
the interval $\bigl[\tfrac23,1\bigr]$ around its centre $\tfrac56$. Thus
the classical Cantorval satisfies the analogue of~(iii) and does have an
interval in the middle. It is not of the type considered in
Theorem~\ref{thm:criterion}, since the series $(3,2;\tfrac14)$ is not fast
convergent.
\end{example}

\begin{remark}[None of the three conditions can be omitted]\label{rem:roles}
Since the sequence is periodic, condition~(ii) fails if and only if
$x_n\le2r_n$ for all~$n$, that is, if and only if $C+C=[0,2]$. The proof
of Theorem~\ref{thm:criterion} shows that
\[
  \textup{(ii)}\ \&\ \textup{(iii)}\ \Longrightarrow\ C+C\ \text{is a Cantorval},
  \qquad
  \textup{(i)}\ \&\ \textup{(ii)}\ \Longrightarrow\ 1\notin\intr(C+C).
\]
Hence a Cantorval $C+C$ with an interval in the middle can only occur when
(i) fails, and the following examples show that each condition is needed.
\begin{center}
\begin{tabular}{lccccl}
\toprule
sequence & $a$ (one period) & (i) & (ii) & (iii) & $C+C$\\
\midrule
$(5,3;\tfrac19)$ & $\tfrac19,\tfrac12$ & $+$ & $+$ & $+$ &
  Cantorval, no interval in the middle\\[2pt]
$(3,2;\tfrac19)$ & $\tfrac1{15},\tfrac{11}{21}$ & $-$ & $+$ & $+$ &
  Cantorval containing $\bigl[\tfrac25,\tfrac85\bigr]$\\[2pt]
$(3,1;\tfrac19)$ & $\tfrac13,\tfrac13$ & $+$ & $-$ & $+$ &
  the interval $[0,2]$\\[2pt]
$(7,4;\tfrac1{12})$ & $\tfrac16,\tfrac35$ & $+$ & $+$ & $-$ &
  Cantor set of measure zero\\
\bottomrule
\end{tabular}
\end{center}
\emph{Without \textup{(i)}.} For $(3,2;\tfrac19)$ we have $\tau=\tfrac58$,
and (i) fails for $i=1$ because $3-2<2\tau$. Condition (ii) holds for
$i=2$, and $\Sigma=\{0,2,3,4,5,6,7,8,10\}$ is a complete residue system
modulo~$9$. So $C+C$ is a Cantorval, and since $N=9>w+1=6$,
Corollary~\ref{cor:middle} gives
$\bigl[\tfrac25,\tfrac85\bigr]\subset C+C$. This is the set
$E(3,3,2,2;\tfrac19)$ considered in~\cite{No}. In the same way
$(4,3;\tfrac19)$, with $a=\bigl(\tfrac1{63},\tfrac{17}{31},\dots\bigr)$,
gives a Cantorval $C+C$ containing $\bigl[\tfrac67,\tfrac87\bigr]$.

\emph{Without \textup{(ii)}.} For $(3,1;\tfrac19)$ the set $C$ is the
classical ternary Cantor set; (i) holds, $\Sigma=\{0,1,\dots,8\}$, but
$C+C=[0,2]$ is not a Cantorval.

\emph{Without \textup{(iii)}.} For $(7,4;\tfrac1{12})$ we have $\tau=1$,
and (i), (ii) hold. But $\Sigma$ has only nine elements, so $C+C$ is
covered by $9^j$ intervals of length $2\cdot12^{-j}$ for every~$j$; it has
measure zero and is therefore a Cantor set.
\end{remark}

\begin{remark}[How much room is there?]\label{rem:room}
Condition (i) gives $k_m\ge2\tau$, $k_{m-1}\ge4\tau$, \dots,
$k_1\ge2^m\tau$, hence $w\ge(2^{m+1}-2)\tau$, that is,
$N\ge2^{m+1}-1$; equality would force equality throughout~(i), which
contradicts~(ii). On the other hand (iii) requires $N\le|\Sigma|\le3^m$.
Therefore
\[
  2^{m+1}\le N\le3^m .
\]
For $m=1$ this is impossible, for $m=2$ it leaves $N\in\{8,9\}$, for $m=3$
it leaves $16\le N\le27$, and the room grows quickly with~$m$. Moreover
$N\le w+1$ by Corollary~\ref{cor:middle}, so the case $N=w+1$ of
Theorem~\ref{thm:main}, in which $\tau=1$, is the extreme one. This also
explains why sequences such as $(7,4;\tfrac1{12})$ or $(8,3;\tfrac1{12})$
cannot work: nine digits cannot cover twelve residues.
\end{remark}

\begin{example}[Two-term blocks]\label{ex:two}
For $m=2$ the pairs $(k_1,k_2)$ with $k_1\le17$ and $\gcd(k_1,k_2)=1$
which satisfy (i)--(iii) are exactly the following:
\begin{align*}
  N=9:&\quad (5,3),\ (7,3),\ (8,3),\ (11,6),\ (12,5),\ (12,7),\ (13,6),\
        (15,7),\ (15,8),\ (17,6);\\
  N=8:&\quad (7,3),\ (9,5),\ (13,7).
\end{align*}
There are infinitely many such pairs: for every integer $t\ge0$ the
sequence
\[
  \bigl(18t+7,\ 9t+3;\ \tfrac19\bigr)
\]
satisfies (i)--(iii). Indeed, here $2\tau=\tfrac14(27t+10)$, so (i) and
(ii) read $9t+4\ge2\tau$ and $9t+3>2\tau$, which is true; and since
$k_2\equiv3\pmod9$ and $3\nmid k_1$, the nine numbers
$\delta_1k_1+\delta_2k_2$ are pairwise incongruent modulo~$9$. The ratios
$k_1/k_2$ are pairwise different, so these sequences are pairwise
non-proportional, and the corresponding Cantor sets have different
sequences~$a$. For instance,
\[
  E(7,3;\tfrac19)\ \text{gives}\ a=\bigl(\tfrac{11}{45},\tfrac{7}{17},\dots\bigr),
  \qquad
  E(8,3;\tfrac19)\ \text{gives}\ a=\bigl(\tfrac{29}{99},\tfrac{13}{35},\dots\bigr),
\]
both with period~$2$. In all the listed cases except $(5,3;\tfrac19)$ and
$(9,5;\tfrac18)$ the inequalities in (i) are strict, so $m_n>r_n$ at the
ends of blocks and the gaps near the centre are given explicitly by
Theorem~\ref{thm:general}. For example, for $C=\frac45E(7,3;\tfrac19)$ the
intervals $\bigl(\tfrac{1}{9^j},\tfrac{7}{5\cdot9^j}\bigr)$, $j\ge1$, are
disjoint from $C-C$.

The sequence $(5,3;\tfrac19)$ is the only one with two-term blocks which
is in \emph{normal form} $N=w+1$, i.e.\ for which $\tau=1$ and no
normalisation is needed: by Remark~\ref{rem:room} we must have
$w+1\in\{8,9\}$, and (i) then leaves only $(5,3;\tfrac19)$,
$(6,2;\tfrac19)$ and $(5,2;\tfrac18)$; the last two violate~(ii).
\end{example}

\begin{example}[Three-term blocks]\label{ex:three}
For $m=3$ the digit set $\Sigma$ has up to $27$ elements, and there are
many more sequences satisfying the conditions (i)--(iii) of
Theorem~\ref{thm:criterion}. In normal form $N=w+1$ we have $w\le26$,
because $N\le27$, and the triples $(k_1,k_2,k_3)$ for which
$(k_1,k_2,k_3;\tfrac1{w+1})$ satisfies (i)--(iii) are exactly the
following eleven:
\begin{gather*}
  (10,5,3;\tfrac1{19}),\quad (11,6,3;\tfrac1{21}),\quad (11,7,2;\tfrac1{21}),\quad
  (12,5,3;\tfrac1{21}),\quad (13,5,3;\tfrac1{22}),\quad (13,7,2;\tfrac1{23}),\\
  (15,5,3;\tfrac1{24}),\quad (13,7,4;\tfrac1{25}),\quad (14,9,3;\tfrac1{27}),\quad
  (15,9,2;\tfrac1{27}),\quad (18,5,3;\tfrac1{27}).
\end{gather*}
For $(10,5,3;\tfrac1{19})$, which corresponds to
$a=\bigl(\tfrac1{19},\tfrac19,\tfrac12,\dots\bigr)$ with period~$3$, the
set $\Sigma$ has only $21$ elements, because $10=5+5$, but they still
represent all $19$ residues modulo~$19$. By contrast,
$(11,5,3;\tfrac1{20})$ satisfies (i) and (ii), but its $23$ digits
represent only $19$ of the $20$ residues, so the criterion does not apply
to it.
\end{example}

\section{Sums of three and more copies}
\label{sec:more}

For $p\ge2$ let $pC=C+\dots+C$ ($p$ summands). If $C=E(x_n)$, then
$pC\subset[0,p]$ is the achievement set of the sequence in which every
$x_n$ is repeated $p$ times; it is symmetric about its centre $\tfrac p2$,
and by Kakeya's theorem
\begin{equation}\label{eq:kakeya-p}
  pC=[0,p]\iff x_n\le p\,r_n\ \text{for all }n .
\end{equation}
For $C=E(5,3;\tfrac19)$ we have $x_{2k-1}/r_{2k-1}=\tfrac54$ and
$x_{2k}/r_{2k}=3$, hence $C+C+C=[0,3]$: the set $C$ is a Cantor set, $C+C$
is a Cantorval with no interval around its centre, and $3C$ is already an
interval. The same happens for all two-term examples of
Theorem~\ref{thm:criterion}: condition~(i) implies $x_n\le3r_n$ for
all~$n$ when $m=2$ and $N\in\{8,9\}$.

With three-term blocks one can do better. To find intervals inside $pC$ we
use the following standard observation.

\begin{lemma}\label{lem:cover}
Let $\Sigma\subset\R$ be finite, $N>1$, and let $U\subset\R$ be a bounded
set such that $U\subset\bigcup_{\sigma\in\Sigma}\frac1N(\sigma+U)$. Then
$U\subset E\bigl(\Sigma;\tfrac1N\bigr)$.
\end{lemma}

\begin{proof}
Let $u_0\in U$. Inductively choose $\sigma_j\in\Sigma$ and $u_j\in U$ with
$u_{j-1}=(\sigma_j+u_j)/N$. Then
$u_0=\sum_{j=1}^{n}\sigma_j/N^j+u_n/N^n$ for every~$n$, and
$u_n/N^n\to0$ because $U$ is bounded.
\end{proof}

\begin{theorem}\label{thm:triple}
Let $C=E(13,7,4;\tfrac1{25})$, that is, the central Cantor set $C_a$ with
the $3$-periodic sequence
$a=\bigl(\tfrac1{25},\tfrac16,\tfrac35,\dots\bigr)$.
Then:
\begin{enumerate}
\item[\textup{(a)}] $C+C$ is a Cantorval and its centre $1$ is not an
  interior point;
\item[\textup{(b)}] $C+C+C$ is a Cantorval and
  $\bigl[\tfrac{11}{24},\tfrac{61}{24}\bigr]\subset C+C+C$; in particular
  its centre $\tfrac32$ is an interior point;
\item[\textup{(c)}] $C+C+C+C=[0,4]$.
\end{enumerate}
\end{theorem}

\begin{proof}
Here $w=24$, $N=25$ and $\tau=1$, so $C\subset[0,1]$, and
$a_n=(x_n-r_n)/r_{n-1}$ gives the stated sequence. One block of
remainders is $r_1=\tfrac{12}{25}$, $r_2=\tfrac5{25}$, $r_3=\tfrac1{25}$.

(a) Conditions (i) and (ii) of Theorem~\ref{thm:criterion} hold because
$13-11=2$, $7-4=3$ and $4>2$. The set $\Sigma$ of the numbers
$13\delta_1+7\delta_2+4\delta_3$, $\delta_i\in\{0,1,2\}$, is
\begin{gather*}
  \{0,4,7,8,11,13,14,15,17,18,20,21,22,24,\\
  26,27,28,30,31,33,34,35,37,40,41,44,48\},
\end{gather*}
and reducing modulo~$25$ one finds all $25$ residues.

(b) We have $3C=E\bigl(\Sigma_3;\tfrac1{25}\bigr)$, where $\Sigma_3$ is the
set of the numbers $13\delta_1+7\delta_2+4\delta_3$ with
$\delta_i\in\{0,1,2,3\}$. A direct inspection shows that $\Sigma_3$
contains all integers from $11$ to $61$ except $16,23,36,49$ and $56$; in
particular, consecutive elements of $\Sigma_3\cap[11,61]$ differ by at
most~$2$. Let $U=\bigl[\tfrac{11}{24},\tfrac{61}{24}\bigr]$. For
$\sigma\in\Sigma_3\cap[11,61]$ the interval $\tfrac1{25}(\sigma+U)$ has
length $\tfrac{50}{24\cdot25}>\tfrac{2}{25}$, so these intervals overlap
consecutively; the first one starts at
$\tfrac1{25}\bigl(11+\tfrac{11}{24}\bigr)=\tfrac{11}{24}$ and the last one
ends at $\tfrac1{25}\bigl(61+\tfrac{61}{24}\bigr)=\tfrac{61}{24}$. Hence
$U\subset\bigcup_\sigma\tfrac1{25}(\sigma+U)$, and $U\subset3C$ by
Lemma~\ref{lem:cover}. On the other hand $x_{3j}=\tfrac{4}{25^j}>
\tfrac{3}{25^j}=3r_{3j}$, so the intervals
$\bigl(\tfrac{3}{25^j},\tfrac{4}{25^j}\bigr)$ are gaps of $3C$ (a sum using
one of the first $9j$ terms of the tripled sequence is at least $x_{3j}$,
any other sum is at most $3r_{3j}$). Thus $3C$ has non-empty interior and
infinitely many gaps, so it is a Cantorval.

(c) This follows from \eqref{eq:kakeya-p}, since $13\le4\cdot12$,
$7\le4\cdot5$ and $4\le4\cdot1$.
\end{proof}

So the four sets $C$, $2C$, $3C$, $4C$ are, in turn, a Cantor set, a
Cantorval without an interval in the middle, a Cantorval with an interval
in the middle, and an interval.

The opposite behaviour is also possible, again with Cantorvals.

\begin{theorem}\label{thm:opposite}
Let $C=\frac87E(6,1;\tfrac19)$, that is, the central Cantor set $C_a$ with
the $2$-periodic sequence $a=\bigl(\tfrac{11}{21},\tfrac1{15},\dots\bigr)$.
Then:
\begin{enumerate}
\item[\textup{(a)}] $C+C$ is a Cantorval and
  $\bigl[\tfrac67,\tfrac87\bigr]\subset C+C$, so its centre $1$ is an
  interior point;
\item[\textup{(b)}] $C+C+C$ is a Cantorval and
  $\bigl(\tfrac{31}{21},\tfrac{32}{21}\bigr)$ is one of its gaps; in
  particular its centre $\tfrac32$ does not even belong to $C+C+C$;
\item[\textup{(c)}] $C+C+C+C=[0,4]$.
\end{enumerate}
\end{theorem}

\begin{proof}
Here $w=7$, $N=9$ and $\tau=\tfrac78$; the series is fast convergent
because $6>1+\tau$ and $1>\tau$, and $a_n=(x_n-r_n)/r_{n-1}$ gives the
stated sequence. In the normalised scale $x_1=\tfrac{16}{21}$ and
$r_1=\tfrac5{21}$.

(a) Condition (ii) of Theorem~\ref{thm:criterion} holds for $i=1$, since
$6>2\cdot1+2\tau$, and $\Sigma=\{0,1,2,6,7,8,12,13,14\}$ is a complete
residue system modulo~$9$. Hence $C+C$ is a Cantorval
(Remark~\ref{rem:roles}), and as $N=9>w+1=8$,
Corollary~\ref{cor:middle} gives
$\bigl[2-\tfrac87,\tfrac87\bigr]\subset C+C$.

(b) Since $x_1>3r_1$, the four sets $jx_1+3E_1$, $j=0,1,2,3$, whose union
is $3C$, are separated; here $E_1\subset[0,r_1]$ is the achievement set of
the first tail. The gap between the second and the third of them is
$(x_1+3r_1,\,2x_1)=\bigl(\tfrac{31}{21},\tfrac{32}{21}\bigr)$, and it
contains~$\tfrac32$. Moreover $3C\supset C+C$ has non-empty interior, and
$x_n>3r_n$ for all odd~$n$ gives infinitely many gaps $(3r_n,x_n)$.

(c) This follows from \eqref{eq:kakeya-p}, since $6\le4(1+\tau)$ and
$1\le4\tau$.
\end{proof}

The Cantor set of Theorem~\ref{thm:opposite} is the first tail of the
Cantor set given by $(3,2;\tfrac19)$ in Remark~\ref{rem:roles}. The
reason for (b) is one of parity: for odd $p$ the centre $\tfrac p2$ is not
a subsum in which every $x_n$ is used the same number of times, and it
falls into a gap of $pC$ as soon as $x_1>p\,r_1$.

\begin{remark}[From $p$ copies to more copies]\label{rem:p}
(1) If $pC$ contains an interval around its centre $\tfrac p2$, then so
does $(p+2)C$: indeed $1\in C+C$, hence $pC+1\subset(p+2)C$.

(2) If $pC$ contains the interval
$\bigl(\tfrac p2-\eta,\tfrac p2+\eta\bigr)$ with $\eta>\tfrac12a_1$, then
$(p+1)C$ contains an interval around its centre: indeed
$x_1\in C$ and $\bigl|x_1-\tfrac12\bigr|=\tfrac12(x_1-r_1)=\tfrac12a_1$, so
$\tfrac{p+1}2$ is an interior point of $pC+x_1\subset(p+1)C$.

(3) In general the passage from $p$ to $p+1$ fails. For even $p$ this is
shown by Theorem~\ref{thm:opposite} (with $p=2$); an even simpler example,
in which the sums are finite unions of intervals, is $C=C_a$ with
$a=\bigl(\tfrac35,\tfrac13,\tfrac13,\dots\bigr)$, for which
$2C=\bigl[0,\tfrac25\bigr]\cup\bigl[\tfrac45,\tfrac65\bigr]\cup\bigl[\tfrac85,2\bigr]$
and
$3C=\bigl[0,\tfrac35\bigr]\cup\bigl[\tfrac45,\tfrac75\bigr]\cup
\bigl[\tfrac85,\tfrac{11}5\bigr]\cup\bigl[\tfrac{12}5,3\bigr]$. For odd
$p$ the question is more delicate, because the parity argument is not
available; we answer it for $p=3$ in Theorem~\ref{thm:three-four}.
\end{remark}

To deal with odd $p$ we first extend the second half of
Theorem~\ref{thm:criterion} to sums of an even number of copies.

\begin{proposition}\label{prop:even}
Let $k_1>\dots>k_m\ge1$ and $N\ge2$ be integers,
$C=\frac1\tau E(k_1,\dots,k_m;\tfrac1N)$, and let $s\ge1$. Put
$F_s=\bigl\{\sum_{i=1}^m\eta_ik_i:\eta_i\in\{-s,\dots,s\}\bigr\}$. If
every positive element of $F_s$ is at least $2s\tau$, and if $2sC$ is not
an interval, then the centre $s$ of\/ $2sC$ is not an interior point of\/
$2sC$.
\end{proposition}

\begin{proof}
Let $X=\tau(2sC-s)=\bigl\{\sum_{j\ge1}f_j/N^j:f_j\in F_s\bigr\}$. Then
$X\subset[-s\tau,s\tau]$, $\pm s\tau\in X$ and
$X=\bigcup_{f\in F_s}\frac1N(f+X)$. If $f\ne0$, then $|f|\ge2s\tau$ and
the piece $\frac1N(f+X)$ lies outside $\bigl(-\tfrac{s\tau}N,\tfrac{s\tau}N\bigr)$.
Hence $X\cap\bigl(-\tfrac{s\tau}N,\tfrac{s\tau}N\bigr)\subset\frac1NX$, and
by induction
$X\cap\bigl(-\tfrac{s\tau}{N^j},\tfrac{s\tau}{N^j}\bigr)\subset\frac1{N^j}X$
for every~$j$. Since $X$ is not an interval, some open interval
$G\subset(-s\tau,s\tau)$ is disjoint from~$X$; then $N^{-j}G$ is disjoint
from $X$ for every~$j$, and these intervals accumulate at~$0$.
\end{proof}

For $s=1$ condition~(i) implies the assumption of
Proposition~\ref{prop:even}: under (i) every positive element of $F_1$ is
at least $\min_i\bigl(k_i-(k_{i+1}+\dots+k_m)\bigr)\ge2\tau$.

\begin{theorem}\label{thm:three-four}
There is a central Cantor set $C$ such that $C+C+C$ and $C+C+C+C$ are
Cantorvals, $C+C+C$ contains an interval around its centre $\tfrac32$, but
the centre $2$ of\/ $C+C+C+C$ is not an interior point of\/ $C+C+C+C$.
\end{theorem}

\begin{proof}
\emph{Step 1: a periodic Cantor set.} Let
$D=\frac{63}{73}E(52,16,5;\tfrac1{64})\subset[0,1]$. Here $w=73$ and
$\tau=\tfrac{73}{63}$; the series is fast convergent because
$52>21+\tau$, $16>5+\tau$ and $5>\tau$, so $D$ is a central Cantor set
(with the $3$-periodic sequence
$\bigl(\tfrac{235}{584},\tfrac{155}{349},\tfrac{121}{194},\dots\bigr)$).
We claim:
\begin{enumerate}
\item[\textup{(D1)}] $3D$ has non-empty interior, and there is a point
  $u\in\intr(3D)$ with $0<u<\tfrac12$;
\item[\textup{(D2)}] $4D$ is not an interval and its centre $2$ is not an
  interior point of~$4D$.
\end{enumerate}
For (D1) note that $\tau\cdot3D=E\bigl(\Sigma_3;\tfrac1{64}\bigr)$, where
$\Sigma_3$ consists of the $64$ numbers $52\alpha+16\beta+5\gamma$ with
$\alpha,\beta,\gamma\in\{0,1,2,3\}$. They are pairwise incongruent
modulo~$64$: the residue modulo~$4$ determines $\gamma$, then the residue
of $13\alpha+4\beta$ modulo~$16$ is determined, its residue modulo~$4$
determines $\alpha$, and finally $\beta$ is determined. By
Lemma~\ref{lem:kenyon}, $3D$ has non-empty interior. Since $0\in\Sigma_3$,
we have $64^{-j}\cdot3D\subset3D$ for every~$j$, so $3D$ has interior
points in $\bigl(0,\tfrac12\bigr)$.

For (D2) we use Proposition~\ref{prop:even} with $s=2$. The smallest
positive number of the form $52\alpha+16\beta+5\gamma$ with
$\alpha,\beta,\gamma\in\{-2,\dots,2\}$ is $5$: for $\alpha=\beta=0$ we get
$5$ and $10$, for $\alpha=0$, $\beta\ge1$ at least $16-10=6$, and for
$\alpha\ge1$ at least $52-32-10=10$. Now $5>4\tau=\tfrac{292}{63}$, which
is both the assumption of Proposition~\ref{prop:even} and, by
\eqref{eq:kakeya-p}, the reason why $4D$ is not an interval.

\emph{Step 2: one more term in front.} Fix $u$ as in (D1) and put
\[
  \lambda=\frac{1}{4-2u},\qquad x_1=1-\lambda=\frac{3-2u}{4-2u},\qquad
  C=\lambda D\cup(x_1+\lambda D).
\]
Then $x_1>2\lambda$ because $u<\tfrac12$, so $C$ is the central Cantor set
obtained from $D$ by adding one step in front, with
$a_1=x_1-\lambda=\frac{1-u}{2-u}$. For every $p$ we have
$pC=\bigcup_{j=0}^{p}\bigl(jx_1+p\lambda D\bigr)$.

The set $3C$ contains $2x_1+3\lambda D$, and
$\tfrac32=2x_1+\lambda u$, because $\tfrac32(4-2u)-2(3-2u)=u$. As
$u\in\intr(3D)$, the centre $\tfrac32$ is an interior point of~$3C$.

The centre of $4C$ is $2=2x_1+2\lambda$, the centre of the piece
$2x_1+4\lambda D$. The neighbouring pieces $x_1+4\lambda D$ and
$3x_1+4\lambda D$ lie in $[x_1,x_1+4\lambda]$ and $[3x_1,3x_1+4\lambda]$, and
$x_1+4\lambda<2<3x_1$ because $x_1>2\lambda$. Hence near the point $2$ the set
$4C$ coincides with $2x_1+4\lambda D$, and by (D2) the point $2$ is not an
interior point of~$4C$.

Finally, $3C$ and $4C$ have non-empty interior, and they have infinitely
many gaps, because near $0$ they coincide with $3\lambda D$ and $4\lambda D$,
and $x_n>4r_n$ for infinitely many terms of~$D$. So both are Cantorvals.
\end{proof}

The proof gives one Cantor set $C$ for every
$u\in\intr(3D)\cap\bigl(0,\tfrac12\bigr)$. Here is an explicit choice.

\begin{proposition}\label{rem:explicit}
The point $u=\tfrac7{31}$ is an interior point of\/ $3D$. Consequently
Theorem~\textup{\ref{thm:three-four}} holds for the central Cantor set
$C=C_a$ with
\[
  a=\bigl(\tfrac{24}{55},\ \tfrac{235}{584},\tfrac{155}{349},\tfrac{121}{194},\
  \tfrac{235}{584},\tfrac{155}{349},\tfrac{121}{194},\ \dots\bigr),
\]
which is $3$-periodic from the second term on.
\end{proposition}

\begin{proof}
Let $K=\tau\cdot3D=E\bigl(\Sigma_3;\tfrac1{64}\bigr)$. Then
$K\subset[0,M]$ with $M=3\tau=\tfrac{73}{21}=3.476\ldots$, and in
increasing order the elements of $\Sigma_3$ are
\begin{gather*}
0,5,10,15,16,21,26,31,32,37,42,47,48,52,53,57,58,62,63,67,68,73,78,83,84,89,\\
94,99,100,104,105,109,110,114,115,119,120,125,130,135,136,141,146,151,152,\\
156,157,161,162,166,167,171,172,177,182,187,188,193,198,203,204,209,214,219.
\end{gather*}
Since $K=\bigcup_{\sigma\in\Sigma_3}\frac1{64}(\sigma+K)$, we have:
\begin{itemize}
\item[$(\ast)$] if $y\in K$, then $64y-\sigma\in K$ for some
  $\sigma\in\Sigma_3$; in particular $\Sigma_3$ meets the window
  $[64y-M,\,64y]$.
\end{itemize}
Let $y_0=\tau u=\tfrac{73}{279}=0.2616\ldots$, so that
$64y_0=16.745\ldots$ We show that $y_0+1$, $y_0+2$ and $y_0+3$ do not
belong to~$K$.
\begin{itemize}
\item $64(y_0+2)=144.745\ldots$, and the window
  $[141.269\ldots,\,144.745\ldots]$ lies strictly between the consecutive
  elements $141$ and $146$ of $\Sigma_3$. By $(\ast)$, $y_0+2\notin K$.
\item $64(y_0+3)=208.745\ldots$, and the window
  $[205.269\ldots,\,208.745\ldots]$ lies strictly between the consecutive
  elements $204$ and $209$. By $(\ast)$, $y_0+3\notin K$.
\item $64(y_0+1)=80.745\ldots$, and the only element of $\Sigma_3$ in the
  window $[77.269\ldots,\,80.745\ldots]$ is $78$. By $(\ast)$,
  $y_0+1\in K$ would imply $y'=64(y_0+1)-78=2.745\ldots\in K$. But
  $64y'=175.71\ldots$, and the window $[172.23\ldots,\,175.71\ldots]$ lies
  strictly between the consecutive elements $172$ and $177$; so
  $y'\notin K$ by $(\ast)$, and therefore $y_0+1\notin K$.
\end{itemize}
All the inequalities used are strict, so the same holds with $y_0$
replaced by any $y$ sufficiently close to~$y_0$. For such $y$ we also
have $y+z\notin[0,M]$ whenever $z\le-1$ or $z\ge4$. By
Lemma~\ref{lem:kenyon}, $K+\Z=\R$; hence $y\in K$. Thus $y_0$ is an
interior point of $K$, that is, $u$ is an interior point of~$3D$.

Since $0<u<\tfrac12$, the construction in the proof of
Theorem~\ref{thm:three-four} applies, with
$a_1=\frac{1-u}{2-u}=\frac{24}{55}$, followed by the sequence of~$D$.
\end{proof}

By Remark~\ref{rem:p}(1), for this set $5C$ again contains an interval
around its centre.

\begin{question}\label{q:odd}
Let $p\ge5$ be odd. If $pC$ contains an interval around its centre, must
$(p+1)C$ contain an interval around its centre? Is there a counterexample
for $p=3$ in which $C$ is the achievement set of a multigeometric series?
More generally, for a given central Cantor set $C$, describe the set of
those $p$ for which $pC$ contains an interval around $\tfrac p2$.
\end{question}

\section{Further remarks}

All our examples of Cantorvals $C+C$ without an interval in the middle
satisfy $m_n\ge r_n$ for infinitely many~$n$, with equality in the case of
$E(5,3;\tfrac19)$. We do not know whether this is the only obstruction.

\begin{question}\label{q:strict}
Let $C$ be a central Cantor set such that $C-C$ is a Cantorval. By
Theorem~\textup{\ref{thm:general}}, if\/ $0\in\intr(C-C)$, then $m_n<r_n$
for all sufficiently large~$n$. Is this condition also sufficient? In
other words, does Conjecture~\textup{\ref{conj}} hold under the additional
assumption that $m_n<r_n$ for all sufficiently large~$n$?
\end{question}

\section{Possible applications}

We end with a few directions in which the examples, and the method behind
them, may be useful. First, the negative answer shows that the structure
of $C_a-C_a$ cannot be read off from its gaps near $0$ alone: a criterion
separating Cantor sets from Cantorvals among the difference sets of central
Cantor sets has to control gaps and intervals away from the centre as
well. On the positive side, Theorem~\ref{thm:general} provides a quick
test for $0\notin\intr(C_a-C_a)$. Second, Theorem~\ref{thm:criterion}
turns the search for such Cantorvals into a finite arithmetic problem, and
Remark~\ref{rem:room} shows that the room for examples grows with the
length of the block. The question whether the centre is an interior point
becomes a question about the digit system, which links the problem with
self-similar tiles and number systems in the spirit of~\cite{Ke,GK}; one
may hope to compute the Lebesgue measure of these Cantorvals in the same
way. Third, $C$ is a null set whose difference set has non-empty interior
and yet is not a neighbourhood of~$0$, in contrast with the Steinhaus
theorem for sets of positive measure; such sets may serve as test cases
for questions about algebraic sums and differences of small sets. Fourth,
Theorems~\ref{thm:triple}, \ref{thm:opposite} and~\ref{thm:three-four}
suggest studying the whole sequence $C$, $2C$, $3C$, \dots\ and the set of
those $p$ for which $pC$ has an interval around its centre, which is a
finer invariant than the first $p$ for which $pC$ is an interval. Finally, the two elementary devices used throughout, namely locating gaps
by comparing a subsum with what remains of the series (`too large or too
small') and the covering argument of Lemma~\ref{lem:cover} for intervals,
apply equally well to other multigeometric sequences whose achievement
sets are not yet understood.

\end{document}